\documentclass[11pt]{article}
\usepackage[a4paper,margin=1in]{geometry}
\usepackage[T1]{fontenc}
\usepackage{lmodern,amsmath,amssymb,amsthm,mathtools}
\usepackage{enumitem,microtype,tikz,etoolbox,placeins}
\usetikzlibrary{shapes.geometric}
\usepackage[hidelinks]{hyperref}
\newtheorem{theorem}{Theorem}
\newtheorem{lemma}[theorem]{Lemma}
\newtheorem{corollary}[theorem]{Corollary}
\newcounter{proofsequence}
\newcounter{proofstep}[proofsequence]
\renewcommand{\theproofstep}{\roman{proofstep}}

\AtBeginEnvironment{proof}{\stepcounter{proofsequence}}
\newcommand{\proofstep}[2]{\par\medskip\refstepcounter{proofstep}\label{#1}%
  \noindent\textup{(\theproofstep)}\quad\emph{#2}\par\nobreak\smallskip}
\newcommand{\cut}{\partial}
\newcommand{\doi}[2]{\href{https://doi.org/#1}{#2}}
\tikzset{vertex/.style={circle,fill=black,inner sep=1.65pt},
  part/.style={draw=black!65,densely dashed,fill=black!4},
  edge/.style={draw=black,line width=.75pt},every picture/.style={font=\small}}

\title{The McCuaig--Ota conjecture for cubic graphs}
\author{Rongchuan Tao\thanks{Corresponding author. E-mail: rctao@hku.hk.}\\
Department of Mathematics\\University of Hong Kong\\Hong Kong, China}
\date{}

\begin{document}
\maketitle
\begin{abstract}
McCuaig and Ota conjectured that for each positive integer $k$ every
sufficiently large 3-connected graph has a connected set of $k$
vertices whose deletion leaves a 2-connected graph. We prove the
conjecture for cubic graphs. More
precisely, if the diameter is at least $4k$, then there is an edge such
that either end can be prescribed in such a set of each order from
one to $k$. The key is to find two sides of the edge on each of which
at least half the orders up to every $t\le k$ are available.
\end{abstract}


\section{Introduction}
A nonempty set $X$ of vertices of a 3-connected graph $G$ is
\emph{contractible} if $G[X]$ is connected and $G-X$ is 2-connected.
McCuaig and Ota~\cite{MO} conjectured that for each positive integer
$k$ every sufficiently large 3-connected graph has a contractible set
of order $k$. We prove the following stronger assertion for cubic graphs.

\begin{theorem}\label{main}
Let $k\ge2$ be an integer and let $G$ be a 3-connected cubic graph of
diameter at least $4k$. There is an edge of $G$ such that, for each
end $v$ of this edge and each integer $h$ with $1\le h\le k$, some
contractible set of order $h$ contains $v$.
\end{theorem}

\begin{corollary}
For every positive integer $k$, every 3-connected cubic graph of order
at least $3\cdot 2^{4k-1}-1$ has a contractible set of order $k$.
\end{corollary}
\begin{proof}
For $k=1$ any vertex suffices. For $k\ge2$, at most
$1+3(2^{4k-1}-1)$ vertices are at distance at most $4k-1$ from any
given vertex. Thus Theorem~\ref{main} applies.
\end{proof}

\paragraph{Previous results.}
Tutte's contractible edge theorem~\cite{Tutte} states that every 3-connected graph with at least 5 vertices contains a contractible edge, which gives the case $k=2$.
McCuaig and Ota~\cite{MO} proved that nine vertices suffice for $k=3$,
and Kriesell~\cite{K00} proved that eight suffice for $k=4$. For $k=5$,
Kriesell~\cite{K07} characterised the cubic exceptions, the largest of
which have order twelve. Vlasova~\cite{Vlasova} proved that thirteen
vertices suffice in general.

For arbitrary $k$, Kriesell~\cite{K01} showed that in every sufficiently
large 3-connected graph one can delete exactly $k$ vertices and leave
a 2-connected graph if the deleted set need not be connected. If
$k\ge5$ and $G$ is 3-connected of order at least $2k+1$,
Karpov~\cite{Karpov} proved that $G$ has a contractible set of order
between $k$ and $2k-4$. For regular graphs under the same hypotheses,
Kriesell~\cite{K07} obtained the interval $[k,3(k-1)/2]$.

Schmidt~\cite[Application~4]{Schmidt} used Mondshein sequences to
construct nested families of contractible subgraphs. Ortlieb and
Schmidt~\cite{OS} studied contractible sets in 3-connected planar
graphs using Schnyder woods. For our purpose it is important to
control how many members of a nested family have order at most $t$,
even when $t$ is small compared with the order of the graph.

\paragraph{Proof outline.}
We first choose an edge $aa'$ and two disjoint sets $A,A'$ containing
$a,a'$, respectively. To prescribe $a$ and obtain order $h$, we can
use a connected set on $A$ alone or join two connected sets across
$aa'$. The same edge must work for all $h\le k$ and for either end.

Why is it enough to obtain half the orders on each side? Suppose that
order $h$ is missing on $A$. We shall have at least $\lceil h/2\rceil$
orders below $h$ on $A$ and at least $\lceil(h-1)/2\rceil$ on $A'$.
Replacing each order $j$ on $A'$ by $h-j$ gives two subsets of
$\{1,\ldots,h-1\}$ whose sizes sum to at least $h$. A common element
gives two sets of total order $h$.

On each side we identify the vertices outside it to a single vertex.
We grow a connected set from the prescribed end, keeping the remaining
graph 2-edge-connected. Each path we add increases the sum of the order
and the size of the edge cut by exactly two. The choice of $aa'$ ensures
that we need avoid at most one specified vertex on each side.

\paragraph{Notation.}
Graphs are finite and simple unless otherwise stated. We follow
Bondy and Murty~\cite{BM}. A vertex set is connected if it induces
a connected graph. Write $\cut_G(X)$ for the set of edges with
exactly one end in $X$. For a subgraph $P$ we write $G-P$ for
$G-V(P)$. When identifying vertices we discard loops and retain
parallel edges.

A graph is 2-edge-connected if it is connected and has no cut edge.
This includes the graph of order one. A 2-edge-connected graph of order
at least three and maximum degree at most three is 2-connected,
since each component obtained by deleting a cut vertex would send at least two edges to it. We also use the fact
that every 3-connected graph is 3-edge-connected.

\section{Two lemmas and the proof of Theorem~\ref{main}}

The first lemma gives two ways to join sets across an edge. In (a)
the two sides have a common 2-connected graph outside them. In (b)
the sides exhaust the graph, but their other connecting edges can
be preserved. We prove the lemma in Section~\ref{sec:sides}.

\begin{lemma}\label{sides}
Let $k\ge2$ be an integer and let $G$ be a 3-connected cubic graph of
diameter at least $4k$. There are disjoint connected sets $A,A'$ of order at least
$k$ and an edge $e=aa'$ with $a\in A$, $a'\in A'$ such that one of
the following holds.
\begin{enumerate}[label=\textup{(\alph*)},itemsep=2pt]
\item The only edge joining $A$ and $A'$ is $e$, and $G-(A\cup A')$
is 2-connected.
\item The sets $A,A'$ partition $V(G)$, and $G[A]$ and $G[A']$ are
2-connected of order greater than $k$. Moreover,
$3\le|\cut_G(A)|\le4$, and at most one edge of $\cut_G(A)$ other
than $e$ has an end at distance at most $k-1$ in $G$ from an end of $e$.
\end{enumerate}
\end{lemma}

On either side we identify all vertices outside it to a single vertex
$u$. The next lemma counts the orders available on that side. Its
second assertion allows us to keep both ends of the one other edge
that may be close to $e$ in (b). We prove it in Section~\ref{sec:count}.

\begin{lemma}\label{count}
Let $G$ be a loopless 3-edge-connected multigraph and let $uv\in E(G)$.
Suppose that $G-u$ is connected of order $M$ and that every vertex
other than $u$ is cubic. Let $\mathcal S$ consist of all sets
$X\subseteq V(G-u)$ such that
\[
 v\in X,\qquad G[X]\text{ is connected},\qquad
 G-X\text{ is 2-edge-connected}.
\]
For each integer $1\le t\le M$, at least $\lceil t/2\rceil$ distinct
orders of sets in $\mathcal S$ lie in $\{1,\ldots,t\}$.

If $G$ is simple and 3-connected and $w\ne v$ is a prescribed neighbour
of $u$, the same conclusion holds for $1\le t<M$ with the additional
requirement that $w\notin X$.
\end{lemma}

\begin{proof}[Proof of Theorem~\ref{main}]
Choose $A,A'$ and $e=aa'$ by Lemma~\ref{sides}. By symmetry it suffices
to prescribe $a$. For $S\in\{A,A'\}$ let $v_S$ be the end of $e$ in
$S$, and let $F_S$ be obtained from $G$ by identifying all vertices
outside $S$ to a vertex $u_S$. Each cut of $F_S$ corresponds to a cut
of $G$ of the same size. Thus $F_S$ is 3-edge-connected. Moreover,
$F_S-u_S=G[S]$ is connected and every vertex of $S$ remains cubic.

Let $\mathcal X_S$ consist of all connected sets $Y\subseteq S$ of
order at most $k$ containing $v_S$ such that $F_S-Y$ is 2-edge-connected
and no edge other than $e$ joins $Y$ to the opposite side.

\proofstep{apply}{For $1\le t\le k$, at least $\lceil t/2\rceil$
distinct orders of sets in $\mathcal X_S$ are at most $t$.}

In case (a) this follows from the first assertion of Lemma~\ref{count}
with $u=u_S$ and $v=v_S$, since $|S|\ge k$ and $e$ is the only edge
between the sides.

In case (b) each vertex of $S$ has at least two neighbours in $S$.
Thus the edges of $\cut_G(A)$ have distinct ends on each side and
$F_S$ is simple. It is also 3-connected. Deleting at most two vertices
of $S$ leaves $F_S$ connected by the 3-connectivity of $G$. Deleting
$u_S$ and at most one further vertex leaves it connected by the
2-connectivity of $G[S]$.

A connected set of at most $k$ vertices containing $v_S$ lies within
distance $k-1$ of $v_S$. By Lemma~\ref{sides}(b) at most one other
edge of the cut has an end this close to an end of $e$. If there is
one, take its end in $S$ as $w$ in Lemma~\ref{count}, since $w\ne v_S$
and $t\le k<|S|$. Otherwise the first assertion suffices.

\proofstep{sum}{For each $1\le h\le k$, one set from $\mathcal X_A$,
possibly joined to one from $\mathcal X_{A'}$, gives a connected set
$X$ of order $h$ containing $a$.}

If $\mathcal X_A$ contains a set of order $h$, take it as $X$.
Otherwise $h\ge2$ by~\eqref{apply}. Let $I$ be the orders up to $h$
in $\mathcal X_A$ and $I'$ the orders up to $h-1$ in $\mathcal X_{A'}$.
By~\eqref{apply},
\[
 |I|+|I'|\ge \lceil h/2\rceil+\lceil(h-1)/2\rceil=h.
\]
Hence $I$ and $\{h-j:j\in I'\}$ intersect, since both are contained in
$\{1,\ldots,h-1\}$. For $i$ in their intersection, take sets of
orders $i$ and $h-i$ on $A$ and $A'$. Their union $X$ is connected
since $e$ joins them.

\proofstep{join}{If $Z$ is a nonempty subset of $S\setminus X$, then
$|\cut_{G-X}(Z)|\ge2$.}

Only $e$ was lost between the sides. If $X$ meets $S$, then
$X\cap S\in\mathcal X_S$ contains $v_S$, so the cut of $Z$ has the
same size as in the 2-edge-connected graph $F_S-(X\cap S)$. Otherwise
$\cut_G(Z)$ has size at least three and loses at most the edge $e$.

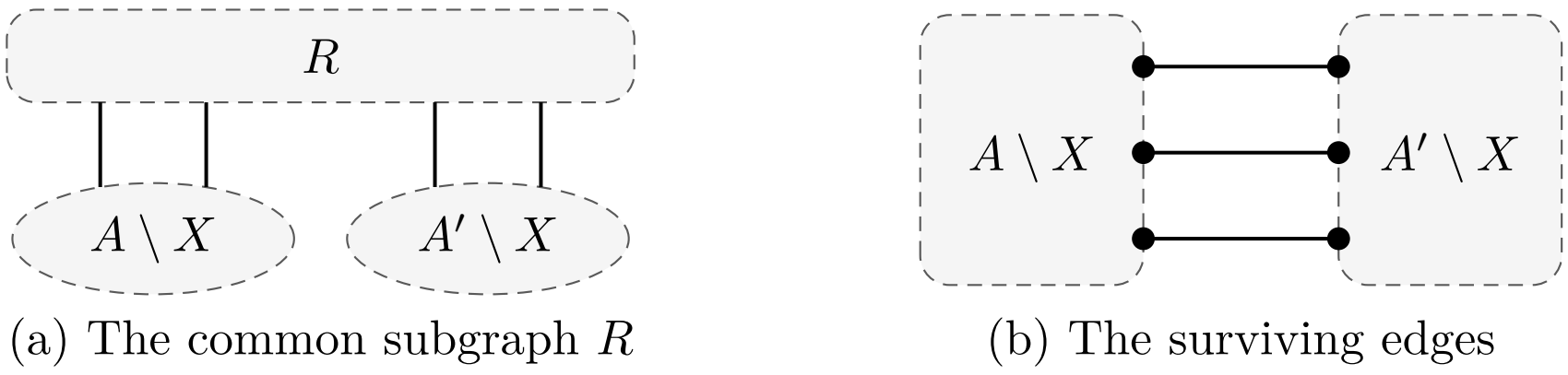
\begin{figure}[htbp]\centering
\begin{tikzpicture}[x=1cm,y=.95cm]
 \begin{scope}
  \path[part,rounded corners=6pt] (-.25,.42) rectangle (4.25,1.12);
  \node at (2,.77) {\(R\)};
  \foreach \x/\lab in {.8/A,3.2/A'}{
    \path[part] (\x,-.61) ellipse (1.01 and .42);
    \node at (\x,-.61) {\(\lab\setminus X\)};
    \foreach \off in {-.38,.38}{\draw[edge] (\x+\off,-.22)--(\x+\off,.42);}
  }
  \node at (2,-1.39) {(a) The common subgraph \(R\)};
 \end{scope}
 \begin{scope}[shift={(6.3,0)}]
  \path[part,rounded corners=6pt] (0,-.96) rectangle (1.60,1.08);
  \path[part,rounded corners=6pt] (3,-.96) rectangle (4.60,1.08);
  \node at (.8,0) {\(A\setminus X\)}; \node at (3.8,0) {\(A'\setminus X\)};
  \foreach \y in {-.61,.04,.69}{
    \draw[edge] (1.6,\y)--(3,\y);
    \node[vertex] at (1.6,\y) {}; \node[vertex] at (3,\y) {};
  }
  \node at (2.3,-1.39) {(b) The surviving edges};
 \end{scope}
\end{tikzpicture}
\caption{The remainder in (a) and the surviving edges in (b).}
\label{fig:join}
\end{figure}

We show that $G-X$ is 2-edge-connected. In (a), a cut of size at most
one would have a part $T$ disjoint from $R=G-(A\cup A')$, since $R$
is 2-connected. Choose $S$ meeting $T$. No edge now joins the sides,
so $\cut_{G-X}(T\cap S)\subseteq\cut_{G-X}(T)$, contrary
to~\eqref{join} (Figure~\ref{fig:join}(a)).

In (b), each component of $G[S\setminus X]$ sends at least two edges
to the opposite side by~\eqref{join}. Only $|\cut_G(A)|-1\le3$ such
edges remain, so each side is connected (Figure~\ref{fig:join}(b)).
A cut of size at most one would leave one side entirely in one part
of the cut. The other part contradicts~\eqref{join}.

In (a) the remainder contains $R$. In (b) the surviving edges have
distinct ends on each side. Thus $G-X$ has order at least three.
Its maximum degree is at most three, so it is 2-connected. Hence
$X$ is contractible.
\end{proof}
\FloatBarrier

\section{Finding the two sides}\label{sec:sides}

Our aim is to obtain (a) by deleting a 2-connected subgraph $R$.
We choose $R$ as large as possible subject to keeping a path between
two distant vertices. Maximality limits the number of edges to $R$
from any connected set that the path can avoid.

\begin{proof}[Proof of Lemma~\ref{sides}]
Choose $p,q$ at distance $D\ge4k$. By Menger's theorem there are three
internally disjoint $pq$-paths. Two form a cycle $C$. Let $s,t$ be the
neighbours of $p,q$, respectively, on the third path. Choose an induced
2-connected subgraph $R$ of maximum order containing $C$ such that
$H=G-R$ contains an $st$-path. We may start with $G[V(C)]$.

\proofstep{avoid}{If a connected set $Y$ in $H$ is disjoint from an
$st$-path in $H$, at most one edge joins $Y$ to $R$.}

Two such edges would have distinct ends in $R$, since each vertex of
$R$ has at least two neighbours in $R$. Join those ends by a path with
interior in $Y$. Adding the path to $R$ and taking the induced subgraph
preserves 2-connectivity and leaves the given $st$-path intact,
contrary to maximality.

\proofstep{chain}{The graph $H$ is connected. Contracting the components
left by deleting its cut edges gives a path from the component containing
$s$ to the one containing $t$.}

A component of $H$ disjoint from an $st$-path would have at most one
edge leaving it in $G$ by~\eqref{avoid}, contrary to 3-edge-connectivity.
Thus $H$ is connected. Contracting the components left by deleting
the cut edges of $H$ gives a tree. A leaf containing neither $s$ nor
$t$ could be avoided by an $st$-path. It would have one edge to the rest
of $H$ and at most one to $R$, again a contradiction. Thus the tree is
a path, possibly trivial (Figure~\ref{fig:chain}). Each component is
either trivial or 2-connected, since it has no cut edge and has maximum
degree at most three.

\begin{figure}[htbp]\centering
\begin{tikzpicture}
 \path[part,rounded corners=7pt] (-.82,.46) rectangle (8.02,2.38);
 \node[ellipse,edge,minimum width=7.2cm,minimum height=1.38cm,outer sep=0pt]
   (cycleC) at (3.6,1.42) {\(C\)};
 \node at (7.55,2.02) {\(R\)};
 \foreach \i in {0,2.4,4.8,7.2}{\path[part] (\i,-.44) ellipse (.68 and .41);}
 \foreach \i in {0,2.4,4.8}{\draw[edge] (\i+.68,-.44)--(\i+1.72,-.44);}
 \draw[edge] (cycleC.west) node[vertex,label=left:\(p\)] {}
   -- (0,-.03) node[vertex,label=below:\(s\)] {};
 \draw[edge] (cycleC.east) node[vertex,label=right:\(q\)] {}
   -- (7.2,-.03) node[vertex,label=below:\(t\)] {};
\end{tikzpicture}
\caption{The cycle \(C\) lies in \(R\). The ovals below it represent the
components obtained from \(H\) by deleting its cut edges. Other edges
to \(R\) are omitted.}\label{fig:chain}
\end{figure}
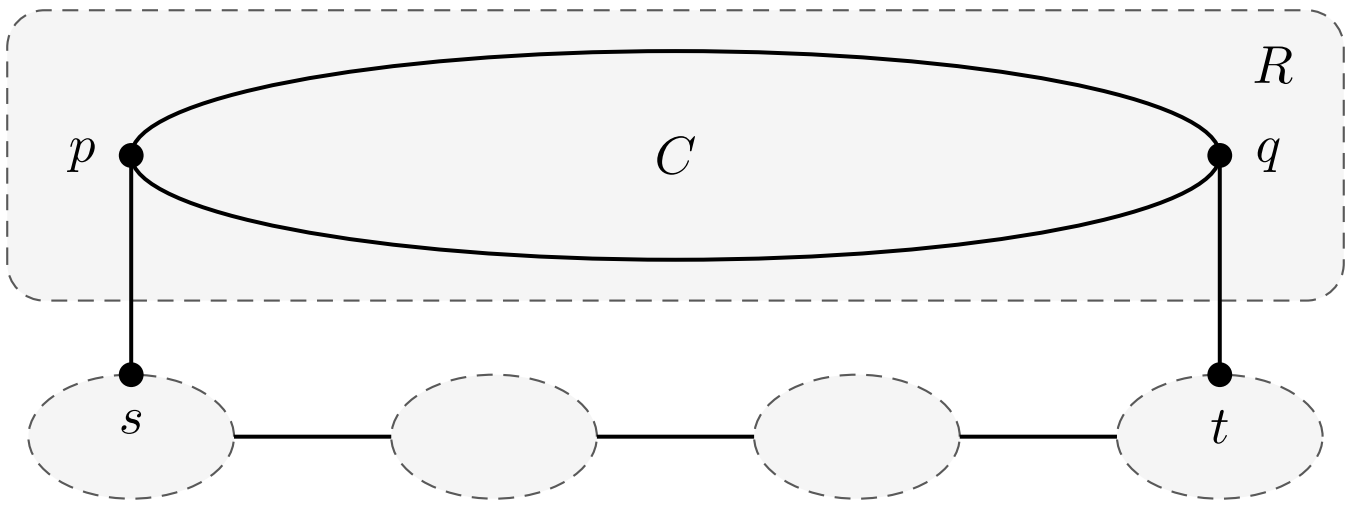

If some cut edge of $H$ leaves at least $k$ vertices on each side,
the two components give (a). Suppose otherwise. An $st$-path in $H$
extends to a $pq$-path, so $|V(H)|\ge D-1$. Starting at $s$, take the
first component at which the total order reaches $k$. Let $A$ be its
vertex set and put $A'=V(G)\setminus A$. Denote the preceding and
following cut edges by $f,g$, using $ps$ or $tq$ at a missing end.

\proofstep{dist}{The graph $G[A]$ is 2-connected of order at least
$2k+1$, and every end of $f$ is at distance at least $2k$ from every
end of $g$.}

The components preceding $A$ have at most $k-1$ vertices altogether.
So do those following $A$, since otherwise $g$ would give (a).
Consequently $|A|\ge D-1-2(k-1)\ge2k+1$, and~\eqref{chain} gives
2-connectivity. From $p$ we can reach either end of $f$ through the
preceding components in at most $k$ edges. Similarly both ends of $g$
are within distance $k$ of $q$. The claimed distance is at least
$D-2k\ge2k$.

The distance bound gives two candidates for $e$, namely $f$ and $g$.
We next bound the number of other edges that can be close to either.

\pagebreak[2]
\proofstep{cut}{At most two edges other than $f,g$ leave $A$.}

Let $u,v$ be the ends of $f,g$ in $A$, respectively. Take a cycle
$C'$ through $u,v$ in $G[A]$ and let $P_1,P_2$ be its two $uv$-paths.
Both have internal vertices by~\eqref{dist}. For $i=1,2$, let $Y_i$
consist of the internal vertices of $P_i$ and the vertices of every
component of $G[A]-C'$ adjacent to one of them. Then $Y_i$ is connected.
An $st$-path that enters $A$ at $u$, follows the other arc to $v$ and
continues to $t$ avoids $Y_i$, even if $s=u$ or $t=v$. Thus at most
one edge joins $Y_i$ to $R$ by~\eqref{avoid}.

Since $u$ and $v$ already have their third edges outside $A$, the sets
$Y_1,Y_2$ cover $A\setminus\{u,v\}$. They need not be disjoint.
Every edge leaving $A$ other than $f,g$ joins $A\setminus\{u,v\}$
to $R$ by~\eqref{chain}. This proves~\eqref{cut} even if $f$ or $g$
itself leads to $R$ (Figure~\ref{fig:arcs}).

\begin{figure}[htbp]\centering
  \begin{tikzpicture}[x=1cm,y=.85cm]
   \path[part] (0,0) ellipse (3.3 and 1.35);
   \draw[edge] (-2.45,0)--(-1.35,.78)--(1.35,.78)--(2.45,0)
   --(1.35,-.78)--(-1.35,-.78)--cycle;
   \draw[edge] (-3.8,0)--(-2.45,0) (2.45,0)--(3.8,0);
   \node[vertex,label=below:\(u\)] at (-2.45,0) {};
   \node[vertex,label=below:\(v\)] at (2.45,0) {};
   \node[above] at (-3.5,0) {\(f\)}; \node[above] at (3.5,0) {\(g\)};
   \node[above] at (0,.78) {\(P_1\)}; \node[below] at (0,-.78) {\(P_2\)};
   \node at (0,0) {\(C'\)};
   \node[vertex] at (-1.35,.78) {}; \node[vertex] at (1.35,-.78) {};
   \draw[edge] (-1.35,.78)--(-1.9,1.57) node[above] {to \(R\)};
   \draw[edge] (1.35,-.78)--(1.9,-1.57) node[below] {to \(R\)};
   \node at (2.54,.72) {\(A\)};
  \end{tikzpicture}
  \caption{At most two edges join $A\setminus\{u,v\}$ to $R$.}
  \label{fig:arcs}
  \end{figure}
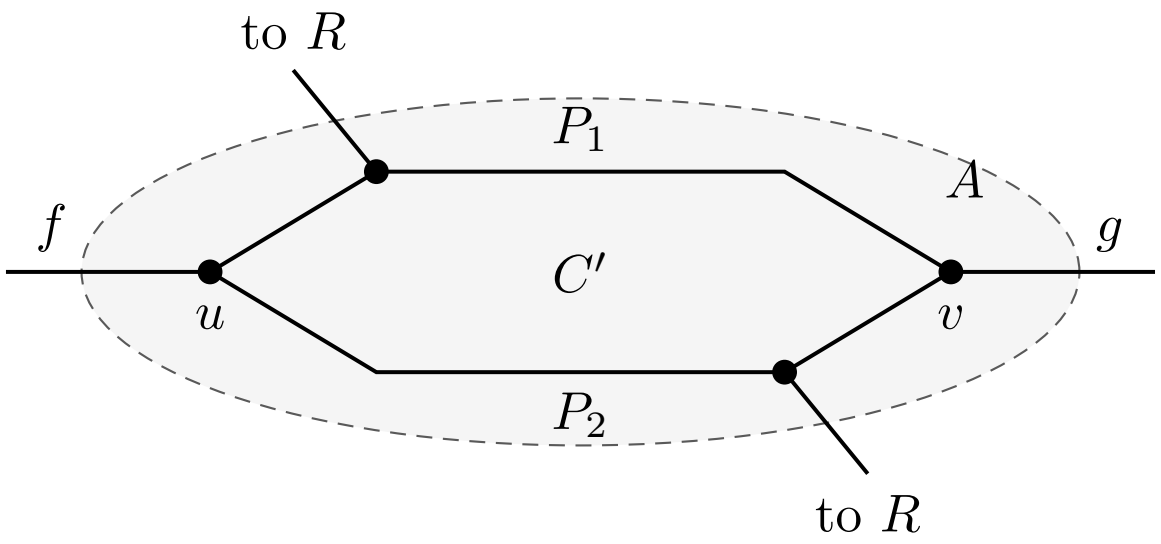

\proofstep{other}{The graph $G[A']$ is 2-connected of order greater
than $k$.}

The portions of $H$ before and after $A$, when present, are joined to
$R$ by $sp$ and $tq$, respectively. Thus $G[A']$ is connected. A cut
edge would leave a component disjoint from $R$, since $R$ is
2-connected. This component would lie in one of the two portions.
Only the cut edge and possibly the edge from that portion to $A$ could
leave it in $G$, contrary to 3-edge-connectivity. Since $G[A']$ contains
$C$, it has more than $k$ vertices. The degree bound now gives
2-connectivity.

It remains to choose $e$. Consider the edges of $\cut_G(A)$ having
an end within distance $k-1$ of an end of $f$, and similarly for $g$.
An edge in both collections would give a walk of length at most
$2(k-1)+1$ between ends of $f$ and $g$, contrary to~\eqref{dist}.
The collections are therefore disjoint. Since
$3\le|\cut_G(A)|\le4$ by 3-edge-connectivity and~\eqref{cut}, one
collection contains at most two edges, including its defining edge.
Taking that edge as $e$ gives (b).
\end{proof}
\FloatBarrier

\section{Counting the orders}\label{sec:count}

The paths used in this proof are components of the graph induced by
the neighbours of the current set other than $u$. The main point is
that if removing one such path creates a cut edge, we can find another
path whose removal does not. This is related to Kriesell's results on
removable paths of degree-two vertices~\cite{K07,K08}.

\begin{proof}[Proof of Lemma~\ref{count}]
We construct a sequence
$\{v\}=X_0\subsetneq X_1\subsetneq\cdots\subsetneq X_k$
of members of $\mathcal S$, all avoiding $w$ when it is prescribed.
It suffices to show that $|X_i|\le2i+1$ and $2(k+1)\ge t$.
Indeed, for $r=\lceil t/2\rceil$ the first $r$ sets then have distinct
positive orders at most $2r-1\le t$.

We have $X_0\in\mathcal S$. Otherwise some partition of $V(G-v)$
into two nonempty sets would have at most one edge between them.
By 3-edge-connectivity each part would send at least two edges to $v$,
contrary to $d_G(v)=3$.

Given $X_i\in\mathcal S$, put $\bar X_i=G-X_i$. If
$V(\bar X_i)=\{u\}$, stop. Write $H=\bar X_i$ for this step and put
\[
 D=\{x\in V(H)\setminus\{u\}:x\text{ has a neighbour in }X_i\}.
\]
Since $H$ is 2-edge-connected, each vertex of $D$ has degree two
in $H$ and sends exactly one edge to $X_i$. All other vertices
of $H$ except possibly $u$ have degree three in $H$.

Each component of $H[D]$ is a path, possibly a single vertex. Indeed,
a cycle in $H[D]$ would be a component of $H$ missing $u$. We try to
add one of these paths to $X_i$.

\proofstep{add}{For any component $P$ of $H[D]$, the graph $H-P$ is
connected. Adding $V(P)$ to $X_i$ increases the sum of the order and
the size of the cut by two.}

Exactly two edges join $P$ to $H-P$. Since $H$ has no cut edge,
each component of $H-P$ requires at least two such edges, proving
connectivity. Put $Y=X_i\cup V(P)$. The two edges enter the cut and
the $|V(P)|$ edges from $P$ to $X_i$ leave it (Figure~\ref{fig:grow}(a)).
Thus
\[
 |Y|+|\cut_G(Y)|=|X_i|+|\cut_G(X_i)|+2.
\]
Every vertex of $P$ has a neighbour in $X_i$, so $Y$ is connected.
We take $X_{i+1}=Y$ whenever $H-P$ has no cut edge and $P$ avoids
$w$ if it is prescribed.

\begin{figure}[htbp]\centering
\begin{tikzpicture}[x=1cm,y=.95cm]
 \begin{scope}
  \path[part,rounded corners=6pt] (-1.67,-.78) rectangle (1.64,-.05);
  \node at (-1.29,-.42) {$X_i$};
  \draw[edge] (-1.69,.75)--(1.69,.75);
  \foreach \x in {-.84,0,.84}{
   \draw[edge] (\x,.75)--(\x,-.33);
   \node[vertex] at (\x,.75) {}; \node[vertex] at (\x,-.33) {};
  }
  \node[vertex] at (-1.69,.75) {}; \node[vertex] at (1.69,.75) {};
  \draw[line width=1.5pt] (-.84,.75)--(.84,.75);
  \node[above] at (0,.75) {$P$};
  \node at (0,-1.43) {(a) Adding $V(P)$};
 \end{scope}
 \begin{scope}[shift={(5.18,0)}]
  \path[part] (-1.75,0) ellipse (.88 and 1.04);
  \path[part] (1.75,0) ellipse (.88 and 1.04);
  \node at (-1.79,0) {$C\ni u$};
  \node at (1.75,.52) {$B$};
  \draw[edge] (-1.01,-.56)--(1.01,-.56) node[midway,below] {$f$};
  \draw[edge] (-1.01,.56)--(1.01,.56);
  \draw[line width=1.5pt] (-.48,.56)--(.48,.56);
  \foreach \x in {-1.01,-.48,0,.48,1.01}{\node[vertex] at (\x,.56) {};}
  \foreach \x in {-1.01,1.01}{\node[vertex] at (\x,-.56) {};}
  \node[above] at (0,.56) {$P$};
  \draw[edge] (1.22,-.07)--(2.28,-.07);
  \draw[line width=1.5pt] (1.47,-.07)--(2.03,-.07);
  \foreach \x in {1.22,1.47,2.03,2.28}{\node[vertex] at (\x,-.07) {};}
  \node[below] at (1.75,-.07) {$Q$};
  \node at (0,-1.43) {(b) A cut edge of $H-P$};
 \end{scope}
 \begin{scope}[shift={(9.99,0)}]
  \coordinate (r) at (-1.17,0); \coordinate (w) at (-.59,.72);
  \draw[edge] (r)--(w)--(.59,.72)--(1.17,0)--(.59,-.72)--(-.59,-.72)--cycle;
  \draw[line width=1.5pt] (r)--(w);
  \foreach \p in {(r),(w),(.59,.72),(1.17,0),(.59,-.72),(-.59,-.72)}
    \node[vertex] at \p {};
  \node[left] at (r) {$u$}; \node[above] at (w) {$w$};
  \node at (0,0) {$\bar X_k$};
  \node at (0,-1.43) {(c) The final cycle};
 \end{scope}
\end{tikzpicture}
\caption{In (a) three edges leave the cut and two enter it. In (b)
deleting $P$ leaves $f$ as the only edge between $B$ and $C$.
The path $Q$ lies entirely in $B$. In (c) the prescribed vertex $w$ remains.}
\label{fig:grow}
\end{figure}
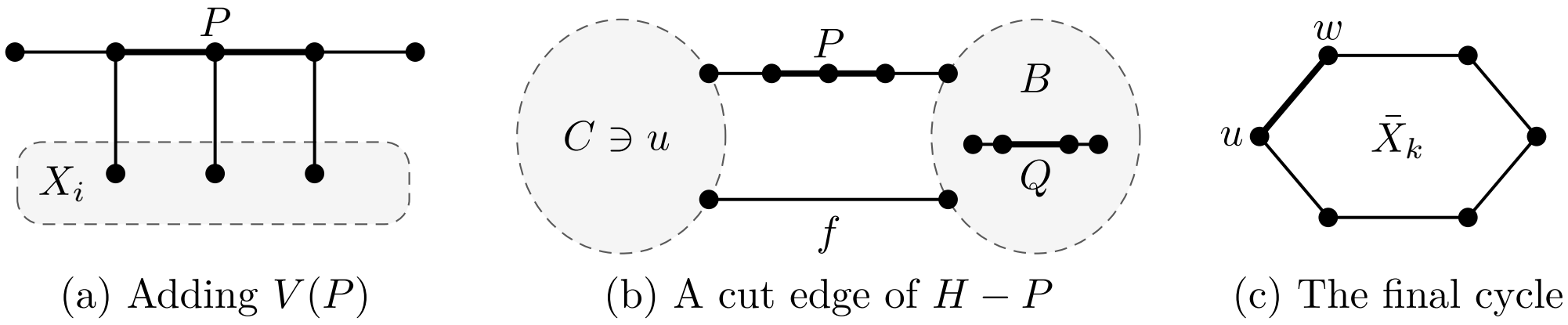

\proofstep{step}{If $H-P$ has a cut edge for some component $P$ of
$H[D]$, then there is a component $Q$ of $H[D]$ with no vertex
adjacent to $u$ such that $H-Q$ is 2-edge-connected.}

Choose a component $P$ of $H[D]$ and a cut edge $f$ of $H-P$ so that
the component of $H-P-f$ not containing $u$ has minimum order over all
such pairs. Let $B$ be its vertex set and $C$ that of the
other component. Since $H$ has no cut edge, $P$ sends one edge to
each of $B,C$. Thus $|\cut_H(B)|=2$ and $H-B$ is connected
(Figure~\ref{fig:grow}(b)).

A cut edge of $H[B]$ would also be a cut edge of $H-P$ separating
fewer vertices from $u$, since $f$ is the only edge from $B$ to $C$.
Thus $H[B]$ has no cut edge. If $B$ were a singleton, its vertex
would have degree two in $H$ and belong to the same component of
$H[D]$ as $P$. Hence every vertex of $B$ has degree at least two in $H[B]$.

Since $|\cut_G(B)|\ge3$ and $|\cut_H(B)|=2$, some vertex of $B$
has a neighbour in $X_i$. Every vertex of $B\cap D$ has both its
edges of $H$ in $H[B]$. Hence $B$ contains an entire component $Q$
of $H[D]$, and no vertex of $Q$ is adjacent to $u$.

Both edges leaving $Q$ in $H$ have their other ends in $B$.
By the argument in~\eqref{add}, $H-Q$ and $H[B]-Q$ are connected.
Any cut edge of $H-Q$ must have both ends in $B\setminus V(Q)$.
Indeed, otherwise $H[B]-Q$ would lie in one component after its
deletion, and putting $Q$ back could not reconnect the graph.
Since $H-B$ is connected and contains $u$, such a cut edge would
separate a proper subset of $B$ from $u$, contrary to the choice
of $P,f$. This proves~\eqref{step}.

\proofstep{stop}{At termination $V(\bar X_k)=\{u\}$ if $w$ is not
prescribed, and $\bar X_k$ is a cycle containing $uw$ otherwise.}

Repeat~\eqref{add} as long as possible. Since $|X_i|$ increases at
each step, the construction terminates after finitely many steps,
say $k$. Put $H=\bar X_k$. Suppose $H-u$ is nonempty, as it must be
if $w$ is prescribed. Then $D$ is nonempty since $G-u$ is connected.

For every component $P$ of $H[D]$, the graph $H-P$ has no cut edge.
Otherwise~\eqref{step} gives a path we can add even if $w$ is
prescribed, since $uw\in E(H)$ in that case. Thus the only reason
we cannot continue is that $w$ is prescribed and $H[D]$ is a single
path $P$ containing $w$.

We now use the extra hypotheses in the second assertion. One of the
two edges leaving $P$ in $H$ is $uw$. Let $x$ be the end outside $P$
of the other edge. Each vertex of $H-P$ other than $u,x$ has no
neighbour in $X_k$ or on $P$. Deleting $\{u,x\}$ from $G$
would separate any such vertices from $X_k$, contrary to 3-connectivity.
Thus $V(H-P)=\{u,x\}$. If $x\ne u$, simplicity gives $d_H(x)\le2$,
whereas $x\notin D$ gives $d_H(x)=3$. Hence $x=u$ and $H$ is a cycle
containing $uw$ (Figure~\ref{fig:grow}(c)).

\proofstep{orders}{We have $|X_i|\le2i+1$ for $0\le i\le k$ and
$2(k+1)\ge t$.}

The sum in~\eqref{add} starts at four, so
$|X_i|+|\cut_G(X_i)|=4+2i$. Since $|\cut_G(X_i)|\ge3$, the first
bound follows. If only $u$ remains, then $4+2k=M+d_G(u)$. If a
cycle of order $c$ remains, each of its vertices other than $u$
sends one edge to $X_k$, and $u$ sends $d_G(u)-2$. Thus
\[
 4+2k=(M+1-c)+(c-1)+(d_G(u)-2)=M+d_G(u)-2.
\]
As $d_G(u)\ge3$, we have $2(k+1)\ge M$ in the first case and
$2(k+1)\ge M-1$ in the second. In either case $2(k+1)\ge t$, as
required.
\end{proof}
\FloatBarrier

\section*{Declaration of generative AI use}
The author used OpenAI GPT6.2 Astra to explore proof strategies,
develop and check arguments, locate references, draft and revise the
manuscript, and draw the TikZ figures. In particular, successive
discussions helped develop the counting argument and the method for
combining sets on the two sides of an edge. The author takes
responsibility for the mathematical arguments and the text.

\end{document}